\documentclass[11pt]{amsart}

\usepackage[T1]{fontenc}
\usepackage{amsfonts,amsmath,amssymb,amsthm,microtype}
\usepackage{xcolor,hyperref}
\hypersetup{
  colorlinks=true,
  linktoc=all,
  linkcolor=blue,
  citecolor=blue,
  urlcolor=blue,
  pdftitle={A short proof of the uniform Sobolev inequality on Kähler spaces},
  pdfauthor={Bin Guo, Jian Song and Jacob Sturm}
}

\DeclareMathOperator{\tr}{tr}
\DeclareMathOperator{\osc}{osc}
\newcommand{\omegaphi}{\omega_{\varphi}}
\newcommand{\omegapsi}{\omega_{\psi}}
\newcommand{\ddc}{i\partial\bar\partial}
\newcommand{\cN}{\mathcal{N}}

\newtheorem{theorem}{Theorem}[section]
\newtheorem{proposition}{Proposition}[section]
\newtheorem{lemma}{Lemma}[section]
\newtheorem{corollary}{Corollary}[section]
\theoremstyle{remark}

\numberwithin{equation}{section}
\allowdisplaybreaks[1]

\title[The uniform Sobolev inequality on K\"ahler spaces]
  {A short proof of the uniform Sobolev inequality\\
   on K\"ahler spaces}
\author[Bin Guo, Jian Song and Jacob Sturm]{Bin Guo $^*$, Jian Song $^\dagger$ and Jacob Sturm $^{\dagger\dagger}$}
\address{$^*$ Department of Mathematics \& Computer Science, Rutgers University, Newark, NJ 07102}
\email{bguo@rutgers.edu}
\address{$^\dagger$ Department of Mathematics, Rutgers University, Piscataway, NJ 08854}
\email{jiansong@math.rutgers.edu}
\address{$^{\dagger\dagger}$ Department of Mathematics \& Computer Science, Rutgers University, Newark, NJ 07102}
\email{sturm@newark.rutgers.edu}
\thanks{Research supported in part by the National Science Foundation under grants
DMS-2303508 and DMS-2505575.}
\date{}

\begin{document}
\raggedbottom

\begin{abstract}
The uniform Sobolev inequality of Guo, Phong, Song and Sturm is a
basic tool for geometric analysis on singular K\"ahler spaces. We give a short
proof of this inequality, based on an $L^\infty$-estimate for the Poisson
equation. We also show that the Sobolev constants at the critical exponent
can be arbitrarily large, in a fixed K\"ahler class on a complex torus
with uniformly bounded volume densities.
\end{abstract}
\maketitle
\enlargethispage{4pt}

\section{Introduction}

The Sobolev inequality is a fundamental tool in geometric analysis. On a
Riemannian manifold, the classical estimates for the Sobolev constant usually
require a lower bound for the Ricci curvature. In the K\"ahler setting,
Guo, Phong, Song and Sturm~\cite{GPSS} established uniform estimates for the
Green's function and the diameter of a large family of K\"ahler metrics,
assuming only an entropy bound for the volume form and no bound on the
curvature. Building on these estimates, they established in~\cite{GPSS-S} a
uniform Sobolev inequality under the same assumptions, and extended it to
singular K\"ahler metrics on K\"ahler spaces with normal singularities. The
small degeneracy assumption on the volume form in these works was
subsequently removed~\cite{GT,GPSS-II, Vu}
independently proved the diameter and local volume non-collapsing
estimates without this assumption.

The uniform Sobolev inequality has since become a building block for
geometric analysis on singular K\"ahler spaces. It leads to the spectral
theorem, to heat kernel and eigenvalue estimates, and to diameter and volume
non-collapsing estimates on such spaces~\cite{GPSS-S}, and it allows
classical techniques such as Moser iteration to be applied in the presence
of singularities. One of its major applications is the K\"ahler
$\mathrm{RCD}$ theory, developed by Sz\'ekelyhidi, Fu, Guo, Song, Sturm and many others \cite{Sze, FGS, GS, CCHSTT, Sze2, GSS-RCD}.

Let $(X,\omega_X)$ be a compact K\"ahler manifold of  $\dim_{\mathbb{C}} X = n\geq 2$ equipped with a smooth K\"ahler metric $\omega_X$. We
assume $\omega_X^n$ is a probability measure after normalization, i.e.
$$\int_X\omega_X^n=1.$$ For a K\"ahler metric $\omega$ on $X$, we set
\[
 V_\omega=\int_X\omega^n,\qquad I_\omega=\int_X\omega\wedge\omega_X^{n-1},
 \qquad \mu=\frac{\omega^n}{V_\omega}=f\omega_X^n.
\]
Thus $\mu$ is a probability measure on $X$ with a smooth and strictly
positive density $f$. For $p>0$, the $p$-th Nash entropy of $\omega$ is
defined by
\[
 \cN_p(\omega)=\int_X|\log f|^p\,d\mu=\int_X f|\log f|^p\,\omega_X^n.
\]
We also write $\bar u=\int_Xu\,d\mu$ for the average of a function $u$.

The purpose of the present note is to give a short proof of the uniform
Sobolev inequality of~\cite{GPSS-II,GPSS-S} in Theorem \ref{thm:sobolev}. 

\begin{theorem}\label{thm:sobolev}
Assume that $\cN_p(\omega)\leq K$ for some $p>n$. Then for any
$1<q<q_p=\frac{np}{np-p+n}$, there exists a constant
$C=C(X,\omega_X,n,p,K,q)>0$ such that
\begin{equation}\label{eq:sobolev}
 \left(\int_X|u-\bar u|^{2q}\,d\mu\right)^{1/q}
 \leq C I_\omega\int_X|\nabla u|_\omega^2\,d\mu
\end{equation}
for all $u\in W^{1,2}(X,\omega)$.
\end{theorem}

An important feature of the estimate \eqref{eq:sobolev} is that it does not
require any curvature bound. Theorem~\ref{thm:sobolev} immediately to K\"ahler currents with bounded Nash entropy and potentials on a compact normal K\"ahler space $X$ as in \cite{GPSS-II}. In Section~\ref{sec:poisson},
we also improve the uniform $L^\infty$-estimate in \cite{GPSS} for the Poisson estimate associated to $(X, \omega)$, whose proof is the key ingredient of this note.

As a direct application of Theorem~\ref{thm:sobolev}, we obtain the Sobolev
inequality for all exponents below the critical exponent, when the volume
density is bounded in $L^{p_0}$ for some $p_0>1$.

\begin{corollary}\label{cor:lp}
Assume that $\|f\|_{L^{p_0}(X,\omega_X^n)}\leq K$ for some $p_0>1$.
Then \eqref{eq:sobolev} holds for any $1<q<q_*=\frac{n}{n-1}$ with
$C=C(X,\omega_X,n,p_0,K,q)$.
\end{corollary}

We would like to remark that one should also be able to use the technique of averaging the heat kernel, introduced in the proof of Ko\l odziej's $L^\infty$-estimate in \cite{GSS-K}, to derive the Sobolev inequality from the heat kernel estimates. Combining the two methods, one can
further obtain sharp bounds for the heat kernel, the Green's function and
the diameter. In the parabolic case, Jian and Song~\cite{Jian-Song} used
the conjugate heat kernel and the Hodge heat flow on one-forms to prove the
Type~I scalar curvature estimate for the K\"ahler-Ricci flow. These works together establish a new framework for developing the linear
theory of nonlinear elliptic and parabolic equations.

We now turn to the critical exponent $q_*$. Zhang and Zhang~\cite{ZZ2}
proved that one can take $q=q_p$ in Theorem~\ref{thm:sobolev}. For $q=q_*$
in Corollary~\ref{cor:lp}, they obtained an estimate with a logarithmic
correction \cite[Theorem~1.3]{ZZ1}. We will show that this correction cannot
be dropped, even when $f$ is uniformly bounded. Let $C_q(\omega)$ be the
best constant in \eqref{eq:sobolev}.

\begin{theorem}\label{thm:torus}
Let $T^n$ be a complex torus of dimension $n\geq 2$ equipped with a
flat  K\"ahler metric $\omega_{T^n}$ satisfying
$\int_{T^n}\omega_{T^n}^n=1$. There exist constants $c, C,  \epsilon_0>0$ and a family of smooth K\"ahler metrics
$\omega_\varepsilon=\omega_{T^n}+\ddc\varphi_\varepsilon$ such that
\begin{equation}\label{eq:failure}
 \omega_\varepsilon\leq C\omega_{T^n},\qquad
 C_{q_*}(\omega_\varepsilon)\geq c\log\frac{1}{\varepsilon},
 \qquad 0<\varepsilon<\varepsilon_0.
\end{equation}
where $C_{q^*}(\omega_\varepsilon)$ are the Sobolev constants for $(X, \omega_\varepsilon)$ and the critical exponent $q^*=\frac{n}{n-1}$.
\end{theorem}

In fact, the potentials $\varphi_\varepsilon$ constructed in
Section~\ref{sec:critical} are uniformly bounded in $C^{1,1}$ and converge
to $0$ in $C^1$. %Since $\varphi_\varepsilon$ is supported in a ball of radius $O(\varepsilon^{1/4})$, it follows from \eqref{eq:failure} that $\omega_\varepsilon^n/\omega_{T^n}^n\to 1$ in $L^p(T^n,\omega_{T^n}^n)$ and $\cN_p(\omega_\varepsilon)\to 0$ for any $1\leq p<\infty$.

\bigskip

\section{The Poisson estimate}\label{sec:poisson}
\enlargethispage{\baselineskip}

We write $\Delta_\omega v=\tr_\omega(\ddc v)$
and $|\nabla v|_\omega^2=\tr_\omega(i\partial v\wedge\bar\partial v)$.
The following $L^\infty$-estimate for the Poisson equation.

\begin{proposition}\label{prop:poisson}
Assume that $\cN_p(\omega)\leq K$ for some $p>n$. Then for any
$\frac{np}{p-n}<r\leq\infty$, there exists a constant
$C=C(X,\omega_X,n,p,K,r)>0$ such that
\begin{equation}\label{eq:poisson}
 \osc_X v\leq C I_\omega\|\Delta_\omega v\|_{L^r(\mu)}
\end{equation}
for all $v\in C^2(X,\mathbb R)$.
\end{proposition}

The case $r=\infty$ was proved in \cite{GPSS-II}. Replacing $\omega$ by $I_\omega^{-1}\omega$ leaves the measure $\mu$ unchanged, and so we can assume that
$I_\omega=1$. For non-constant $v$, we may assume by approximation and scaling that
$v$ is smooth and $\|g \|_{L^r(\mu)}=1$, where $$g=\Delta_\omega v. $$
After subtracting a median from $v$, we can assume that $\mu\{v>0\}\leq 1/2$ and
$\mu\{v<0\}\leq 1/2$. Since $\osc_X v=\sup_X v+\sup_X(-v)$,
it suffices by symmetry to bound 
$$M=\sup_X v.$$

 We choose a smooth non-decreasing function $\chi$ with
$\chi(t)=0$ for $t\leq 0$ and $\chi(t)=1$ for $t\geq 1$, and set
\begin{equation}\label{eq:h}
 h=\chi(v)+b\sqrt{1+g^2},
\end{equation}
where $b\in \mathbb{R}^+$ is the unique constant such that $h^n\mu$ is a probability
measure. Since $\int_X\chi(v)^n\,d\mu\leq 1/2$ and
$\|g\|_{L^n(\mu)}\leq\|g\|_{L^r(\mu)}=1$, we have
\begin{equation}\label{eq:b}
 b\leq \|h\|_{L^n(\mu)}=1\leq  \|\chi(v)\|_{L^n(\mu)} + b \| (1+g^2)^{1/2}\|_{L^n(\mu)} \leq 2^{-1/n}+2b.
\end{equation}
By Yau's theorem~\cite{Yau}, there is a unique smooth solution $\psi$ of
\begin{equation}\label{eq:aux}
 \omegapsi^n=h^n\omega^n,\qquad
 \omegapsi=\omega+\ddc\psi>0,\qquad \sup_X\psi=0.
\end{equation}

\begin{lemma}\label{lem:comparison}
$$M\leq 1+\frac{1}{nb}\|\psi\|_{L^\infty(X)}. $$
\end{lemma}

\begin{proof}
On $\{v\geq 1\}$, we have $h=1+b\sqrt{1+g^2}$ and 
\[
 \Delta_\omega\psi=\tr_\omega\omegapsi-n
 \geq n \left(\omega_\psi^n/\omega^n\right)^{1/n} -n  = n(h-1)=nb\sqrt{1+g^2}>-nb\,\Delta_\omega v.
\]
It follows by the maximum principle that $v(x_0)<1$ at a maximum point $x_0$ of $nbv+\psi$. Since
$\psi\leq 0$, we obtain
\[
 nbM-\|\psi\|_{L^\infty(X)}\leq nbv(x_0)+\psi(x_0)\leq nb.\qedhere
\]
\end{proof}

We now use the entropy bound to estimate $\|\psi\|_{L^\infty(X)}$.

\begin{lemma}\label{lem:psi}
There exists a constant $C=C(X,\omega_X,n,p,K,r)>0$ such that
$$\|\psi\|_{L^\infty(X)}\leq C. $$
\end{lemma}

\begin{proof}
Since $[\omega]=[\omegapsi]$ and $I_\omega=1$, it
suffices by \cite[Corollary~4.1]{GPSS} to bound $\cN_s(\omega)$ and
$\cN_s(\omegapsi)$ for $s=p(1-n/r)>n$. Observe that 
\begin{align*}
\cN_s(\omega) & = \int_X |\log f|^s d\mu \leq \left(\int_X |\log f|^p d\mu\right)^{s/p} \left(\int_X d\mu\right)^{1-s/p} \\
&= \cN_p(\omega)^{s/p} \leq K^{s/p} 
\end{align*}
 In view of \eqref{eq:aux} and
$s/p+n/r=1$, H\"older's inequality gives
\begin{align*}
 \cN_s(\omegapsi)
 &=\int_X |\log(h^n f)|^s h^n\,d\mu
 \leq C\int_X h^n\big(|\log f|^s+|\log h|^s\big)\,d\mu\\
 &\leq C\|h\|_{L^r(\mu)}^n\cN_p(\omega)^{s/p}
       +C\int_X(1+h^r)\,d\mu\leq C.
\end{align*}
Here we have used $t^n|\log t|^s\leq C(1+t^r)$ for $t>0$, and
$\|h\|_{L^r(\mu)}\leq 3$ by \eqref{eq:h} and \eqref{eq:b}.
\end{proof}

Proposition~\ref{prop:poisson} immediately follows from
Lemmas~\ref{lem:comparison} and~\ref{lem:psi}, since
$b\geq(1-2^{-1/n})/2$ by \eqref{eq:b}.

\bigskip
\section{Proof of Theorem~\ref*{thm:sobolev}}\label{sec:sobolev}

We can now complete the proofs of Theorem~\ref{thm:sobolev} and
Corollary~\ref{cor:lp}.

\begin{proof}[Proof of Theorem~\ref{thm:sobolev}]
We fix 
$$1<q<q_p = \frac{np}{np-p+n}, \qquad r=\frac{q}{q-1}>\frac{np}{p-n}. $$ For any $u\in C^\infty(X,\mathbb R)$, we let $m$ be a median of $u$, i.e. 
$$\mu(u<m)<1/2, \qquad \mu(u>m) <1/2. $$
Set
$w=(u-m)_+$ and $Z=\{w=0\}$. Obviously, $\mu(Z)\geq 1/2$. 

We solve the
auxiliary Poisson equation
\begin{equation}\label{eq:aux-poisson}
 \Delta_\omega v= - w^{2q-2} + 
 \lambda\,\mathbf 1_Z,\qquad
 \lambda=\frac{1}{\mu(Z)}\int_X w^{2q-2}\,d\mu,\qquad \min_X v=0.
\end{equation}
For fixed $\omega$, we have $$v\in W^{2,r}(X)\subset C^0(X)$$ by standard elliptic estimates and Sobolev embedding theorem, since $r>n$.
Therefore we can apply \eqref{eq:poisson} applies after  smooth approximation in $W^{2,r}(X)$. Since $\min_X v=0$, $\mu(Z)\geq 1/2$ and $(2q-2)r=2q$, we have
\begin{equation}\label{eq:v}
 \|v\|_{L^\infty(X)}\leq C I_\omega
 \big(\|w^{2q-2}\|_{L^r(\mu)}+\lambda\big)
 \leq C I_\omega\|w\|_{L^{2q}(\mu)}^{2q-2}.
\end{equation}

We now test \eqref{eq:aux-poisson} against $w^2/(v+\delta)$ for
$\delta>0$, and  integration by parts gives
\[
 \int_X\frac{w^{2q}}{v+\delta}\,d\mu = \int_{X\setminus Z}\frac{w^{2q}}{v+\delta}\,d\mu
 =\int_X|\nabla w|_\omega^2\,d\mu
 -\int_X\left|\nabla w-\frac{w}{v+\delta}\nabla v\right|_\omega^2\,d\mu
 \leq\int_X|\nabla w|_\omega^2\,d\mu.
\]
Letting $\delta\to 0$ and applying \eqref{eq:v}, we have
\[
 \|w\|_{L^{2q}(\mu)}^{2q}\leq\|v\|_{L^\infty(X)}
 \int_X|\nabla w|_\omega^2\,d\mu
 \leq C I_\omega\|w\|_{L^{2q}(\mu)}^{2q-2}\int_X|\nabla w|_\omega^2\,d\mu.
\]
The same estimate holds for $(m-u)_+$, and hence
$\|u-m\|_{L^{2q}(\mu)}^2\leq C I_\omega\int_X|\nabla u|_\omega^2\,d\mu$.
Finally, since $\mu(X)=1$, we have
$|\bar u-m|\leq\|u-m\|_{L^{2q}(\mu)}$ by H\"older's inequality. Immediately,
\eqref{eq:sobolev} follows from the triangle inequality.
\end{proof}

\begin{proof}[Proof of Corollary~\ref{cor:lp}]
Since $t|\log t|^p\leq C(p,p_0)(1+t^{p_0})$ for $t>0$, a bound for
$\|f\|_{L^{p_0}(X,\omega_X^n)}$ gives a bound for $\cN_p(\omega)$ for any
$p>n$. The corollary
follows from Theorem~\ref{thm:sobolev} as $q_p$ increases to $q_*$ as $p\to\infty$, .
\end{proof}

\bigskip

\section{The critical exponent}\label{sec:critical}

We fix a point $o\in T^n$ and choose holomorphic coordinates $z$ centered
at $o$ such that $\omega_{T^n}=\ddc|z|^2$ on the ball $\{|z|^2<S\}$ for some
$0<S<1$. Throughout this section, we write $s=|z|^2$ and $B_b=\{s<b\}$.

Let $\varphi=\varphi(s)$ be a smooth radial function on $B_S$ with
$\omegaphi=\omega_{T^n}+\ddc\varphi>0$, and set $a(s)=s(1+\varphi'(s))$.
The eigenvalues of $\omegaphi$ with respect to $\omega_{T^n}$ are $a'(s)$
in the radial direction and $a(s)/s$ in the remaining $n-1$ directions.
Hence for any radial function $u$, we have
\begin{equation}\label{eq:det}
 \frac{\omegaphi^n}{\omega_{T^n}^n}
 =\left(\frac{a(s)}s\right)^{n-1}a'(s),\qquad
 |\nabla u|_{\omegaphi}^2=\frac{s|u'(s)|^2}{a'(s)}.
\end{equation}
Since $\int_{B_b}\omega_{T^n}^n=\kappa_n b^n$ with $\kappa_n=(2\pi)^n$,
we obtain by integration
\begin{equation}\label{eq:radial}
 \int_{B_b}\omegaphi^n=\kappa_n a(b)^n,\qquad
 \int_{B_b}|\nabla u|_{\omegaphi}^2\,\omegaphi^n
 =n\kappa_n\int_0^b a(s)^{n-1}|s u'(s)|^2\,\frac{ds}{s}.
\end{equation}

The factor $a'(s)$ cancels in the Dirichlet integral. If $a(s)$ is almost constant on $\{\varepsilon<s<R\}$, a cut-off
function which is linear in $\log s$ gives a factor of
$1/\log(R/\varepsilon)$ in this integral. This suggests using a multiple of
the Fubini-Study metric.

\begin{proof}[Proof of Theorem~\ref{thm:torus}]
Let $R=\sqrt{\varepsilon}$ with $2R<S$. We first modify the flat metric on
$B_{2R}$. Let $\eta$ be a smooth nonincreasing function on $[0,\infty)$
with $\eta=1$ on $[0,1]$ and $\eta=0$ on $[2,\infty)$. We set
\[
 \varphi_\varepsilon(s)=\int_s^S\eta(t/R)\frac{t}{\varepsilon+t}\,dt,
 \qquad \omega_\varepsilon=\omega_{T^n}+\ddc\varphi_\varepsilon,
\]
where $\varphi_\varepsilon$ is extended by zero outside $B_S$.
A straightforward calculation gives
\begin{align*}
 a_\varepsilon(s)&=s(1+\varphi_\varepsilon'(s))
 =s-\eta(s/R)\frac{s^2}{\varepsilon+s},\\
 a_\varepsilon'(s)&=1-\eta(s/R)
 +\eta(s/R)\left(\frac{\varepsilon}{\varepsilon+s}\right)^2
 -\frac{\eta'(s/R)}R\frac{s^2}{\varepsilon+s}.
\end{align*}
Since the last term lies between $0$ and $2\|\eta'\|_{L^\infty}$, we have
$0<a_\varepsilon'\leq C$ and $0<a_\varepsilon/s\leq 1$. It follows that
$0<\omega_\varepsilon\leq C\omega_{T^n}$. Moreover,
$0\leq\varphi_\varepsilon\leq 2R$, $|\varphi_\varepsilon'|\leq 1$ and
$|s\varphi_\varepsilon''|=|a_\varepsilon'-a_\varepsilon/s|\leq C$.
Since $\varphi_\varepsilon$ vanishes outside $B_{2R}$, its gradient is
bounded by $C\sqrt R$ and its real Hessian is uniformly bounded. The
densities $f_\varepsilon=\omega_\varepsilon^n/\omega_{T^n}^n$ are
uniformly bounded and equal to one outside $B_{2R}$. Hence
$f_\varepsilon\to 1$ in $L^p$ and $\cN_p(\omega_\varepsilon)\to 0$ for
any $1\leq p<\infty$, since $t|\log t|^p$ extends continuously to $t=0$.

On $B_R$, the function $s+\varphi_\varepsilon(s)$ agrees with
$\varepsilon\log(\varepsilon+s)$ up to a constant. In particular,
\[
 a_\varepsilon(s)=\frac{\varepsilon s}{\varepsilon+s}
 \quad\text{for }0\leq s\leq R,\qquad
 \frac{\varepsilon}{2}\leq a_\varepsilon(s)\leq\varepsilon
 \quad\text{for }\varepsilon\leq s\leq R.
\]
By cohomology, $V_{\omega_\varepsilon}=I_{\omega_\varepsilon}=1$. We write
$\mu_\varepsilon=\omega_\varepsilon^n$ and
$L=\log(R/\varepsilon)=\frac12\log(1/\varepsilon)$, and take as our test
function
\[
 u_\varepsilon(s)=
 \begin{cases}
  1,&0\leq s\leq\varepsilon,\\
  \log(R/s)/L,&\varepsilon<s<R,\\
  0,&\text{elsewhere}.
 \end{cases}
\]
By \eqref{eq:radial}, we have
$\mu_\varepsilon(B_R)\leq\kappa_n\varepsilon^n$, and so
$\bar u_\varepsilon\leq 1/2$ for all sufficiently small $\varepsilon$.
Since $u_\varepsilon=1$ on $B_\varepsilon$, it follows that
\[
 \|u_\varepsilon-\bar u_\varepsilon\|_{L^{2q_*}(\mu_\varepsilon)}^2
 \geq\frac14\mu_\varepsilon(B_\varepsilon)^{1/q_*}
 =\frac14\big(\kappa_n(\varepsilon/2)^n\big)^{1/q_*}
 =c\,\varepsilon^{n-1}.
\]
On the other hand, $s u_\varepsilon'=-1/L$ on $\{\varepsilon<s<R\}$, and
so by \eqref{eq:radial},
\[
 \int_{T^n}|\nabla u_\varepsilon|_{\omega_\varepsilon}^2\,d\mu_\varepsilon
 =\frac{n\kappa_n}{L^2}\int_\varepsilon^R
   a_\varepsilon(s)^{n-1}\,\frac{ds}{s}
 \leq \frac{n\kappa_n\varepsilon^{n-1}}{L}.
\]
Comparing these two estimates gives $C_{q_*}(\omega_\varepsilon)\geq cL$,
as desired.
\end{proof}

\bigskip
\bigskip
\noindent{\bf Acknowledgements.} Proposition \ref{prop:poisson} was initially proved for $r=\infty$ with an elementary proof inspired by \cite{Jian-Song}. The authors would like to thank Wangjian Jian for insightful discussions.

\medskip

\noindent{\bf Declaration of AI use.} This work was carried out with substantial
assistance from AI (ChatGPT Astra 6.3). The example in Theorem \ref{thm:torus} is entirely due to AI. 

\end{document}